\documentclass[11pt]{article}
\usepackage[margin=2.5cm]{geometry}
\usepackage{amsmath,amssymb,amsthm,cite,enumerate}
\usepackage{booktabs}
\usepackage[hidelinks]{hyperref}
\usepackage{esint}
\usepackage{tikz}
\usepackage[normalem]{ulem}
\usetikzlibrary{calc,intersections,through,backgrounds,patterns,arrows.meta, math,through,bending}

\allowdisplaybreaks

\newtheorem{theorem}{Theorem}
\newtheorem{proposition}[theorem]{Proposition}
\newtheorem{lemma}[theorem]{Lemma}

\newtheorem*{theorem*}{Theorem}

\theoremstyle{definition}
\newtheorem{definition}[theorem]{Definition}
\newtheorem{remark}[theorem]{Remark}

\newcommand{\wt}{w_\triangle}

\newcommand{\R}{\mathbb{R}}
\newcommand{\N}{\mathbb{N}}
\newcommand{\Z}{\mathbb{Z}}

\newcommand{\T}{\mathbb{T}}
\newcommand{\eps}{\varepsilon}
\newcommand{\intd}{\mathrm{d}}

\numberwithin{equation}{section}
\numberwithin{theorem}{section}

\title{Wigner crystallization in the plane}
\author{C. B. Muratov\footnote{Dipartimento di Matematica,
    Universit\`a di Pisa, Largo Bruno Pontecorvo 5, 56127 Pisa, Italy}
  \and T. M. Simon\footnote{Institut f\"{u}r Analysis und Numerik,
    Universit\"{a}t M{\"u}nster, 48149 M{\"u}nster, Germany}}
\date{\today}

\begin{document}
\maketitle

\begin{abstract}
  We report a computer-assisted proof of crystallization for point
  charges confined to a plane and interacting through the
  three-dimensional Coulomb potential in the presence of a uniform
  neutralizing background on the same plane. By building a calibration
  from discrete null-Lagrangians, we prove that triangular lattices
  uniquely minimize the Coulomb energy among all competitors in
  compatible periodic boxes. To this end, we localize the problem to
  Voronoi cells by Fenchel--Legendre duality with an explicit
  comparison potential. We then fit the resulting lower bound to a
  candidate calibration built from the geometry and topology of the
  Voronoi tessellation and verify the calibration property via
  certified interval arithmetic. Exploiting rigidity, we also give
  sufficient conditions for Korn-type inequalities and the validity of
  the Cauchy--Born rule.  Finally, we find that on square boxes, which
  are never compatible, there are infinitely many particle numbers for
  which the minimizers are slightly strained triangular lattices, and
  infinitely many others for which no minimizer is a Bravais lattice
  and defects are unavoidable.
\end{abstract}

\section{Introduction}

The purpose of this note is to announce a computer-assisted proof of
crystallization for a system of charged particles confined to a
plane. The idea that a gas of electrons in a uniform neutralizing
background would crystallize into a lattice when their repulsive
interaction is dominant goes back to Wigner \cite{wigner34}. To state
it more precisely, consider $N \gg 1$ unit charges with positions
$X_i \in \R^3$ that are confined to a body $\Omega \subset \R^3$ in
the presence of a uniform neutralizing charge density
\cite{wigner38,lieb75,lewin19}. The energy of these electrons, up to
an additive constant, is given by
\begin{align}
  \label{eq:EN3D}
  E_N(\{X_i\}) = \frac12 \sum_{i \not= j} {1 \over |X_i - X_j|} -
  \sum_i U_\Omega(X_i),
\end{align}
where $| \cdot |$ denotes the Euclidean distance and $U_\Omega$ is the
electrostatic potential of the uniformly distributed neutralizing
charge in $\Omega$. The potential $U_\Omega$ is the unique
distributional solution vanishing at infinity of
$\Delta U_\Omega + 4 \pi N |\Omega|^{-1} \chi_\Omega = 0$, where
$\chi_\Omega$ is the characteristic function of $\Omega$. Wigner
suggested that in the macroscopic limit, namely, in the limit
$N \to \infty$, the charges minimizing $E_N$ would arrange themselves
into a body-centered cubic (BCC) lattice \cite{wigner34,fuchs35}. This
result among {\em Bravais lattices} was recently proved, using a
computer-assisted approach, in \cite{mn:cmp26+} (see also
\cite{luo26yukawa} for another computer-assisted proof).

To avoid the question of exactly how the charges arrange themselves
into a lattice at large but finite $N$ when the lattice is generally
incompatible with the geometry of $\Omega$ and when boundary layer
effects are present near $\partial \Omega$, a standard approach is to
replace the set $\Omega$ with a flat three-dimensional torus
$\T = [0, 1)^3$ and consider periodized configurations
$\{X_i\}_{i=1}^N$ on a rescaled torus $\T_N = \sqrt[3]{N} \T$ that
normalizes the charge density to unity. The corresponding Coulomb
energy then becomes, again up to an additive constant,
\begin{align}
  \label{eq:EN3DG}
  E_N(\{X_i\}) = \frac12 \sum_{i \not= j} G_N(X_i - X_j),
\end{align}
where $G_N$ is, up to a factor of $4 \pi$, the zero-mean periodic
Green's function of the Laplacian in $\T_N$, i.e., the unique periodic
distributional solution of
\begin{align}
  \label{eq:G}
  -\Delta G_N = 4 \pi \left( \sum_{p \in \sqrt[3]{N} \Z^3} \delta_p -
  N^{-1} \right),  \qquad \int_{\T_N} G_N \, d^3 x = 0,
\end{align}
where $\delta_p$ is the three-dimensional Dirac delta centered at
$p$. For a {\em compatible} torus, i.e., when $N = 2 n^3$ for
$n \in \N$, Wigner crystallization would amount to the fact that the
BCC lattice of covolume one minimizes the energy $E_N$ among all
possible configurations of distinct charge positions $X_i \in
\T_N$. It is a separate question whether this lattice also minimizes
the energy {\em uniquely}, up to translations and admissible rotations
of the BCC lattice, or whether minimizers on a {\em non-compatible}
torus are small affine distortions of the BCC lattice for $N \gg 1$.

While the concept of Wigner crystallization was originally proposed in
three space dimensions and as such is believed to be relevant to the
structure of dense nuclear matter in astrophysical contexts
\cite{pethick95}, the first experimental realization of Wigner
crystallization came from the electrons confined to the surface of
liquid helium \cite{grimes79}. Since then many experimental
realizations of two-dimensional Wigner crystallization for charges
confined to a flat two-dimensional material interface have been
reported \cite{andrei88,smolenski21,zhou21}, and direct imaging
revealed the expected triangular lattice structure \cite{crandall71}
of the two-dimensional Wigner crystal
\cite{mitchell98,li21,tsui24}. Mathematically, Wigner crystallization
in the plane can be recast in the above terminology by setting
$\Omega = \T^\lambda_N \times \R$, where
$\T^\lambda_N = \sqrt{N} \, \T^\lambda$ and
$\T^\lambda = [0, \lambda^{1/2}) \times [0, \lambda^{-1/2})$ is a
two-dimensional flat torus of area 1 with the aspect ratio
$\lambda \in (0, 1]$, except the charges are confined to
$\T_N^\lambda \times \{0\}$ and the neutralizing background is
replaced with the uniform measure supported on the $z = 0$ plane (the
latter is physically achieved by gating). Thus the energy of the
system is given by \eqref{eq:EN3DG}, in which $G_N$ should be replaced
by $G_N^\lambda = G_N^\lambda(x, z)$ satisfying
\begin{align}
  \label{eq:GHa}
  -\Delta G_N^\lambda = 4 \pi \delta(z) \left( \sum_{p \in \sqrt{N \lambda} \,
  \Z \times \sqrt{N \over \lambda} \, \Z} \delta_p(x) - N^{-1} \right), \qquad
  \lim_{|z| \to \infty} G_N^\lambda (\cdot, z) = 0,
\end{align}
where $X = (x, z)$, with $x \in \R^2$ being the horizontal component
and $z \in \R$ the vertical component of $X \in \R^3$, $\delta(z)$ is
the one-dimensional delta-function centered at $z = 0$, and
$\delta_p(x)$ is the two-dimensional delta-function centered at
$p \in \R^2$. We will be primarily concerned with the case
$\lambda = 1$ and $N \gg 1$, as in three dimensions, but will also
allow $\lambda$ to be equal or close to $\lambda_0 = 1 / \sqrt{3}$, as
no compatible tori exist with the triangular lattice for $\lambda = 1$
and any $N \in \N$.

For a covolume-one Bravais lattice restricted to $\T^\lambda_N$ that
fits exactly $N$ charges, the energy density $E_N/N$ is easily seen to
become independent of $\lambda$ in the limit $N \to \infty$. It gives
rise, up to a factor of $\frac12$, to the Epstein zeta function
$Z_\Lambda(s) = \sum_{p \in \Lambda \backslash \{0\}} {1 \over
  |p|^{2s}}$ of the covolume-one lattice $\Lambda \subset \R^2$,
analytically continued to $s = 1/2$, see
\cite{lewin22,serfaty,petrache17}. In this class the energy density is
known to be uniquely minimized, up to translations and rotations, by
the covolume-one triangular lattice $\Lambda = \triangle$, where
\begin{align}
  \label{eq:triang}
  \triangle = v_1 \mathbb Z + v_2 \mathbb Z, \qquad v_1 = (
  2 d_\triangle, 0), \qquad v_2 = (d_\triangle, d_\triangle \sqrt{3}),
\end{align}
with $d_\triangle = 1/\sqrt[4]{12}$ being its half-period
\cite{rankin53,cassels59,diananda64,ennola64,bonsall77}. This
classical result may be viewed as a consequence of the minimality of
lattice theta functions in two dimensions \cite{montgomery88} (see
also \cite{blanc15} for a review). It was also conjectured to minimize
the renormalized energy of the unit density two-dimensional Riesz gas
with the $1/|x|$ kernel and proved to be the minimizer among
covolume-one Bravais lattices \cite{petrache17}. Furthermore,
minimality among all point charge configurations was shown to be true
\cite{petrache20}, conditional on the validity of the Cohn--Kumar
conjecture concerning the universal minimality of the triangular
lattice in two dimensions \cite{cohn07}.

Establishing the minimality of the triangular lattice with respect to
the Coulomb energy among all point charge configurations in the plane
on large compatible tori would amount to proving {\em
  crystallization}---a fundamental attribute of many systems of
interacting particles, whereby translational symmetry is spontaneously
broken, resulting in the onset of long-range spatial order
\cite{blanc15}. Only precious few results of this type currently exist
for systems of classical particles interacting via a pair potential
\cite{heitmann80,radin81,wagner83,theil06}, and until recently proving
crystallization for particles with genuinely long-range interaction
potentials would have been considered a very difficult problem and out
of reach (for an unrepresentative exception, see
\cite{suto05,suto06}). This perception, however, is beginning to
change dramatically with the advent of modern AI tools. In October
2026, over 700 manuscripts authored by OpenAI were made available to
the public, claiming to resolve a number of open mathematical
problems. Among them are optimality of the triangular lattice against
logarithmic repulsion on square tori \cite{openai26coulomb}, as well
as optimality of the triangular lattice against repulsive Riesz
interactions in the limit $N \to \infty$ \cite{openai26universal} and
the proof of the two-dimensional Cohn--Kumar conjecture
\cite{openai26universal,openai26atomic}. These results have not yet
been independently verified. Nevertheless, assuming the validity of
\cite{openai26universal,openai26atomic} yields, via \cite{petrache20},
the proof of minimality of the triangular lattice with respect to the
energy in \eqref{eq:EN3DG} with $G_N$ replaced by $G_N^\lambda$ on
compatible tori. We note, however, that no uniqueness claims have been
made in any of these AI-generated arguments and, hence, in themselves
they do not yet establish the triangular lattice nature of {\em all}
the energy minimizers of the considered problem in the macroscopic
limit $N \to \infty$.

In this note, we announce a direct proof of the minimality of the
triangular lattice against the Coulomb energy in \eqref{eq:EN3DG} with
$G_N$ replaced by $G_N^\lambda$ for compatible tori, e.g., for
$\lambda = 1/\sqrt{3}$ and $N = 2 n^2$ with $n \in \N$. We also
establish uniqueness of these minimizers, up to translations and
compatible rotations. Importantly, we go beyond compatible tori and
investigate the structure of minimizers on non-compatible tori in the
macroscopic limit $N \to \infty$, such as the square tori,
$\lambda = 1$. To this aim, we quantify the deviations of the energy
minimizing configurations of $N \gg 1$ charges from an ideal
covolume-one triangular lattice via the rigidity estimates obtained
from the energy by a calibration argument involving the
characteristics of the associated Voronoi tessellation. We show that
the energy excess of these configurations controls the number of
ill-behaved Voronoi cells, as well as Voronoi cell deviations from a
regular hexagon of unit area. As $N \to \infty$, we show that most
Voronoi cells have 6 edges and are quantitatively close to a regular
hexagon, and the fraction of ill-behaved Voronoi cells tends
asymptotically to zero. This establishes the local picture of the
Wigner crystal in two space dimensions. The rigidity results can then
be used to show that some crystalline minimizers for compatible tori
maintain their periodicity via a small affine distortion for small
deviations of the aspect ratio. We also give examples of sequences of
$N \to \infty$ for which the minimizers are Bravais lattices obtained
by a small affine distortion of the triangular lattice on square tori,
demonstrating crystallization for a fixed geometric mismatch. We then
produce other sequences of $N \to \infty$ for which the minimizers on
square tori are {\em never} Bravais lattices, requiring defects to
accommodate a greater geometric mismatch. Together with a
  bounded-excess construction, this gives an explicit counterexample
to microscopic periodicity of minimizers of a crystallization problem
in the macroscopic limit $N \to \infty$.

The proofs have been obtained in a collaboration between the authors
and the AI tools (Claude Opus 5.5 and GPT-6 Astra), using the
OpenAI-generated proof of crystallization for the two-dimensional
logarithmic Coulomb gas \cite{openai26coulomb} as a blueprint. The
authors reinterpreted the chief argument of \cite{openai26coulomb} as
a global calibration, using discrete null-Lagrangians to produce a
sharp lower bound on the energy that quantifies the deviations of the
configuration from the triangular lattice (for another striking
example of the success of such an approach that motivated this study,
see \cite{dmss:jams26+}).

The calibration is built by using a duality argument similar to the
one that appeared in \cite{lms:jns20,dmrs:sima20} in the context of
micromagnetics, followed by an application of the Euler characteristic
formula on a torus in the spirit of the proofs of optimal disk packing
density in the plane \cite{gruber99,fejestoth,heitmann80}.  In this
sense, we refine the classical local lower bounds of Onsager
\cite{onsager39} and of Lieb and Narnhofer \cite{lieb75} to be sharp
at the triangular lattice.  Other notable uses of the Euler
characteristic are Hales' proof of the honeycomb conjecture
\cite{hales01} and crystallization for energies that exactly localize
to Voronoi cells \cite{bourne14c,bourne14w}.  Our null-Lagrangians are
of geometric-topological nature, similar to the ones that underlie
crystallization proofs for short-range interactions
\cite{radin81,theil06,e09,wagner83,heitmann80}, where they encode a
discrete Gauss--Bonnet theorem \cite{deluca18}.

We also point out that higher dimensional sphere packings due to Hales
\cite{hales05}, Hales and McLaughlin \cite{hales10} in three
dimensions, Viazovska \cite{viazovska17} in 8 dimensions, and Cohn,
Kumar, Miller, Radchenko, and Viazovska \cite{cohn17} in 24 dimensions
also rely on various notions of calibrations, or can be interpreted as
such.  While the latter two rely on Fourier-side arguments that have
no direct analogue to our approach, the topological bookkeeping of
Hales \cite{hales05} does, see Section \ref{sec:outline} for details.

As in \cite{openai26coulomb}, proving that the constructed
null-Lagrangian is indeed a calibration then reduces to a
computer-assisted evaluation of some integrals using certified
interval arithmetic.  In our case, these integrals only depend on two
parameters, and their computation only relies on the Ewald sum
representation of the electrostatic potential of the triangular
lattice together with straightforward quadrature formulas and Taylor
remainder estimates.

The obtained calibration provides minimality of the triangular
lattice, along with its rigidity that, in turn, yields uniqueness of
minimizers, up to translations and rotations, and a characterization
of the deviations from the triangular lattice in terms of energy
excess. We then show that almost perfectly matched domains remain
crystalline for certain orientations of the crystalline lattice. We
conclude by constructing explicit examples of configurations for
different sequences of $N \to \infty$ which possess either very low
excess or relatively high excess. In the first case, we establish that
minimizers are Bravais lattices that converge asymptotically to a
triangular lattice as $N \to \infty$, while in the second case the
minimizer is never a Bravais lattice for any element of the sequence
of $N \to \infty$, and for which defects are unavoidable.

The rest of this note is organized as follows. In Section~2 we
introduce the setting and state our main results: the minimality and
uniqueness of the triangular lattice on flat tori, its persistence
under small deformations of compatible tori, the rigidity estimates in
terms of the excess energy (Section~\ref{sec:rigidity}), and the
existence of good and bad sequences of particle numbers on square
tori. In Section~\ref{sec:outline} we outline the proof of minimality.
We first construct null-Lagrangians of charged convex polygons and of
periodic Voronoi diagrams from a signed decomposition of the Voronoi
cells into right triangles (Section~\ref{sec:decomposition_cell}). We
then localize the Coulomb energy to the triangular columns via
Fenchel--Legendre duality and an explicit comparison potential
(Section~\ref{sec:localize}), reduce the resulting lower bound to two
functions of a single variable, and fit the calibration to the
triangular lattice. The resulting local inequalities are verified by
certified interval arithmetic.  Further details of the proofs will be
given in a forthcoming paper.

We wish to mention that the same approach applies to systems of points
in the plane interacting via two-dimensional (logarithmic) repulsive
Coulomb interaction with a uniform neutralizing background, leading to
the formation of Abrikosov lattice \cite{ms:abrik}.

\paragraph{Acknowledgements} 
C.B.M. is a member of INdAM/GNAMPA and acknowledges the MUR Excellence
Department Project awarded to the Department of Mathematics,
University of Pisa, CUP I57G22000700001. T.M.S. is funded by the
Deutsche Forschungsgemeinschaft (DFG, German Research Foundation)
under Germany's Excellence Strategy EXC 2044/2–390685587, Mathematics
Münster: Dynamics–Geometry–Structure. T.M.S. also thanks the Erwin
Schrödinger International Institute for Mathematics and Physics at the
University of Vienna for partial support during the Workshop
``Microstructures in Materials'', where this work was first presented,
as well as I. Tobasco and F. Theil for helpful discussions during the
workshop. The authors acknowledge the use of AI tools (Claude Opus 5.5
and GPT-6 Astra) and take full responsibility for the paper's content.

\section{Setup and main results}
In order to probe how a macroscopically large system of point charges
arranges itself under Coulomb interactions, we impose that on a
larger, intermediate scale, the arrangement is already periodic (see
\cite{lewin19} for further discussion).

\begin{definition}
  For the aspect ratio $\lambda \in (0, 1]$, recall that
  $\T^\lambda := [0, \lambda^{1/2}) \times [0, \lambda^{-1/2})$ is a
  two-dimensional flat torus of area 1 and let
  $\T^\lambda_N := \sqrt{N} \T^\lambda$. We also identify
  $\T^\lambda_N$ with
  $\R^2 / (\sqrt{N \lambda} \, \Z \times \sqrt{N / \lambda} \, \Z)$.
  The \emph{admissible class} of $N$ distinct particles, each carrying
  a unit charge in $\T_N^\lambda$, is
\begin{align}
  \mathcal{A}^\lambda_{N} := \Big\{ \{a_i\}_{i=1}^N \subset \T_N^\lambda:  a_i
  \neq a_j \text{ for } i\neq
  j\Big\}. 
\end{align}
Each point $a_i \in \T^\lambda_N$ is the position of the $i$-th charged
particle in the plane.
\end{definition}

The Coulomb interaction of the particles may be viewed as the
interaction of $N$ unit charges in a uniform neutralizing background,
all placed in $\T^\lambda_N \times \{0\}$.

\begin{definition}
  \label{def:U}
  We write points $X \in \R^3$ as $X = (x,z)$ with $x \in \R^2$ and
  $z \in \R$.  Let $N \in \N$.  The \emph{Coulomb potential}
  associated with the point charges $\{a_i\} \in \mathcal{A}_N^\lambda$ is
  the unique periodic distributional solution
  $U : \T_N^\lambda \times \R \to \R$ of the equation
  \begin{align}
    -\Delta U (x,z)  = 4\pi \delta(z)\left(\sum_{i=1}^N
    \delta_{a_i}(x) - 1 \right)
  \end{align}
  that is continuous outside $\{(a_i, 0)\}$ and satisfies
  $\lim_{|z| \to \infty} U(x,z) = 0$ for all $x \in \T^\lambda_N$.
  % , see   Lemma \ref{lemma:green}.
  For $1 \leq i \leq N$ we subtract the singular contribution of the
  $i$-th particle to get the \emph{regular part} of the potential in
  the neighborhood of $X_i = (a_i, 0)$:
  \begin{align}
    U^\mathrm{reg}_i (X) := U(X) - \frac{1}{|X-X_i|},
  \end{align}
  where $| \cdot |$ denotes the Euclidean distance in
  $\R^2 / (\sqrt{N \lambda} \, \Z \times \sqrt{N/\lambda} \, \Z)
  \times \R$, and we extended $U^\mathrm{reg}_i$ by continuity to
  $X_i$.  In total, the \emph{Coulomb energy density} of
  $\{a_i\} \in \mathcal{A}_N^\lambda$ is then
  \begin{align}
    w(\{a_i\}) := \frac{1}{2N} \sum_{i=1}^N U^\mathrm{reg}_i(a_i,0).
  \end{align}
  We note that for every fixed $N$ and $\lambda$, the minimum of $w$
  over $\mathcal A_N^\lambda$ is attained. Indeed, by superposition
  and translation invariance we have
  \begin{align*}
    w(\{a_i\})
    = \frac12 \lim_{x \to 0} \left( G^\lambda_N(x, 0) - {1 \over |x|} \right)
    +\frac{1}{2N}\sum_{i\neq j}G_N^\lambda(a_i-a_j,0),
  \end{align*}
  and as $G_N^\lambda(x,0)=|x|^{-1}+ R_N^\lambda(x)$ with
  $R_N^\lambda(x)$ continuous, the limit in the above expression
  exists.  Furthermore, since $w$ tends to $+\infty$ whenever two
  particles collide, compactness of $(\T_N^\lambda)^N$ yields
  existence of minimizers.

  Similarly, we can define the energy density of the covolume-one
  triangular lattice $\triangle$ by solving
  \begin{align}
    -\Delta U_\triangle (x,z)  = 4\pi \delta(z)\left(\delta_0(x) - 1\right)
  \end{align}
  distributionally for
  $U_\triangle : (\R^2 / \triangle) \times \R \to \R$ continuous
  outside the origin and satisfying
  $\lim_{|z|\to \infty} U_\triangle(x,z) = 0$.  The regular part is
  $U^\mathrm{reg}_\triangle(X) := U_\triangle(X) -\frac{1}{|X|}$,
  again after continuous extension to 0, and
  \begin{align}
    w_\triangle := \frac12 U^\mathrm{reg}_\triangle(0).
  \end{align}
\end{definition}

\subsection{Minimality}

Our first theorem states that for an aspect ratio $\lambda \in (0, 1]$
and any number of particles $N \in \N$, the Coulomb energy density of
any configuration of point charges $\{a_i\} \in \mathcal{A}_N^\lambda$
is bounded from below by that of the triangular lattice, irrespective
of whether $\T_N^\lambda$ is compatible with a triangular lattice. The
latter is defined as follows.

\begin{definition}
  \label{def:compat}
  Let $\lambda \in (0,1]$ and $N \in \N$.  We say that $\T_N^\lambda$
  is compatible with a covolume-one triangular lattice if there exists
  $R \in \operatorname{SO}(2)$ such that $R\triangle$ is
  $\T_N^\lambda$-periodic as a subset of $\R^2$. Such an $R$ is
  referred to as compatible.
\end{definition}

Note that the above definition is not vacuous, as an infinite sequence
of compatible tori is given by $\T^\lambda_N$ with
$\lambda = 1/\sqrt{3}$ and $N = 2n^2$ for $n \in \N$. Determining all
compatible tori is a standard arithmetic problem that can be recast in
terms of Eisenstein integers $\Z[e^{i\pi/3}]$, see, e.g.,
\cite{hardy,conway,bernstein97}. A torus $\T^\lambda_N$ is compatible
only if $\lambda$ is a rational multiple of $\sqrt{3}$, and for
$\lambda = 1 / \sqrt{3}$ it is compatible if and only if $N = 2 L$,
where $L = m^2 + m n + n^2$ for some $m, n \in \Z$ is a L\"oschian
number.  Furthermore, there are finitely many rotations modulo $\pi/3$
in Definition \ref{def:compat}, and for $\lambda = 1 / \sqrt{3}$ the
rotation is unique (modulo $\pi / 3$) if and only if
$N = 2 m^2 \cdot 3^{n-1}$, where $m,n \in \N$ and every prime factor
of $m$ is $\equiv 2 \pmod 3$ \cite{conway}.

\medskip

Below is our theorem concerning the minimality of $\triangle$.

\begin{theorem}\label{thm:bound}
  For $N \in \N$ and aspect ratio $\lambda \in (0, 1]$, consider $N$
  distinct particles arranged in $\T_N^\lambda$, i.e., let
  $\{a_i\} \in \mathcal A^\lambda_N$.  Then the following hold:
  \begin{enumerate}[(i)]
  \item We have a universal lower bound
    \begin{align}\label{eq:universal_bound}
      w(\{a_i\}) \geq w_\triangle.
    \end{align}
  \item If $\T_N^\lambda$ is compatible with a covolume-one triangular
    lattice, we have equality in the universal bound if and only if
    there exists a compatible $R \in \operatorname{SO}(2)$ such that
    $\{a_i\} = (a_1 + R\triangle )\cap \T_N^\lambda$.  There
    exist at most finitely many such $R$.
  \item If $\T_N^\lambda$ is not compatible with a covolume-one
    triangular lattice, the universal lower bound is not attained.
\end{enumerate}
\end{theorem}

\begin{remark}\label{remark:minimality}
  We make three observations.
  \begin{enumerate}[a)]
  \item Theorem \ref{thm:bound} remains valid for $N$ particles
    distributed in $\T_{\Lambda_N} = \R^2 / \Lambda_N$, where
    $\Lambda_N \subset \R^2$ is a Bravais lattice with covolume $N$,
    i.e., if the rectangular torus $\T^\lambda_N$ is replaced by a
    parallelogram $\T_{\Lambda_N}$ of area $N$ with periodic boundary
    conditions.

  \item By Theorem \ref{thm:bound}(i) and \cite[Propositions 1.4 and
    6.1]{petrache17}, for $\lambda = 1$ the universal bound
    \eqref{eq:universal_bound} is saturated in the limit
    $N \to \infty$ in the sense that
    \begin{align}
      \lim_{N \to \infty} \min_{\mathcal{A}_N^\lambda} w = w_\triangle,
    \end{align}
    even though $\T_N^\lambda$ is never compatible.
    
  \item For $\lambda = 1 / \sqrt{3}$ and $N = 2 m^2 \cdot 3^{n-1}$,
    with $m,n \in \N$ and every prime factor of $m$
    $\equiv 2 \pmod 3$, the unique minimizer of $w$ is
    $\left( R_{\frac{(n-1) \pi} {2}} \triangle \right) \cap
    \T^\lambda_N$, up to translations, where
    $R_\theta \in \operatorname{SO}(2)$ is the rotation by angle
    $\theta$.
  \end{enumerate}
\end{remark}

Furthermore, we demonstrate that slightly deforming a torus with
perfect matching leads to a purely affine deformation of the
crystal. This corresponds to compressive loading in either horizontal
or vertical direction. In the following theorem we show that when this
loading is sufficiently small, the lattice persists, at least for some
lattice orientations that minimize the energy without loading. For
simplicity we choose to perturb around $\lambda_0 = 1 / \sqrt{3}$.

\begin{theorem}
  Let $\lambda_0 = 1/\sqrt{3}$ and $N \in \N$ be such that
  $\T_N^{\lambda_0}$ is compatible with a covolume-one triangular
  lattice.  Then there exists $\delta = \delta(N)>0$ with the
  following property: Let $(R_i)_{i=1}^n$ be the rotations (modulo
  $\pi/3$), such that $R_i \triangle$ is $\T_N^{\lambda_0}$-periodic.
  Let $\lambda \in (\lambda_0 - \delta, \lambda_0 + \delta)$ and
  $L_\lambda := \operatorname{diag} (\sqrt{\lambda / \lambda_0},
  \sqrt{\lambda_0 / \lambda}) \in \R^{2\times2}$.  Then the
  minimizers of $w$ over $\mathcal{A}_N^\lambda$ are given (up to
  translations) by $L_\lambda R_j \triangle \cap \T_N^\lambda$ for any
  $1 \leq j \leq n$ that attains
  $\displaystyle \min_{1 \leq i \leq n} w(L_\lambda R_i \triangle \cap \T_N^\lambda)$.
\end{theorem}

\begin{remark}
  In the spirit of Remark \ref{remark:minimality}(a), the statement
  remains true for general linear maps
  $L \in \operatorname{SL}_2(\R)$, i.e., $L \in \R^{2\times 2}$ with
  $\det L =1$, which are close to the identity.  In that case, the
  torus $\T^{\lambda_0}_N$ needs to be slightly sheared. Also, under
  the assumptions of Remark \ref{remark:minimality}(c) the minimizer
  is a small affine distortion of the unique compatible triangular
  lattice, hence the Cauchy--Born rule (see below) holds for
  sufficiently small compressive loading.
\end{remark}

\subsection{Rigidity}\label{sec:rigidity}

We now turn to the question of rigidity: If the Coulomb energy density
$w$ is almost that of the triangular lattice, how close is the
configuration to a triangular lattice?  For related geometric
optimization problems, Gruber proved that asymptotically optimal
configurations for suitable moment functionals exhibit an
asymptotically regular hexagonal structure \cite{gruber01}, with
arguments of this kind going back to
\cite{toth40,fejestoth,heitmann80}.

We aim for a similar, but more far-reaching version of rigidity.
Ideally, we want to have a defect-free configuration where we can
separate two mechanisms of distortion.  First, there could be a
long-range deformation of the triangular lattice by an affine map.
This is the Cauchy--Born approximation \cite{born}, see also a review
article \cite{ericksen08}.  Second, individual particles can deviate
from their deformed lattice sites on the microscopic scale of the
lattice period.  Ruling out this possibility amounts to proving that
the Cauchy--Born approximation is exact, in which case it is instead
called the Cauchy--Born rule \cite{ericksen08}.

We call a quantitative estimate in $L^2$-based norms that captures
these effects a Korn-type inequality, see \cite{korn09} for the
original work in linear elasticity and \cite{horgan95} for a review
article.  The nonlinear version is the famous geometric rigidity
theorem of Friesecke, James, and M{\"u}ller \cite{friesecke02r}.  On a
discrete level, such estimates often arise from the continuum versions
via interpolation constructions, see for example \cite{braides07,
  schmidt09} and the references in \cite{schmidt25}.  Genuinely
discrete derivations can be found in \cite{schmidt25} or in works on
the validity (and failure) of the Cauchy--Born rule by Friesecke and
Theil \cite{friesecke02} and by Conti, Dolzmann, Kirchheim, and
M{\"u}ller \cite{conti06} in discrete models with finite-range
interactions.  Further work on the Cauchy--Born rule can be found in
\cite{e07,hudson12,ortner13,braun16}.

We emphasize that all these works on discrete models
\emph{assume} the existence of a reference lattice for the particles
in question, i.e., they presuppose crystallization. In particular,
Friesecke and Theil \cite{friesecke02} and Conti, Dolzmann, Kirchheim,
and M{\"u}ller \cite{conti06} use calibration arguments, but their
discrete analogues of the classical null-Lagrangians are defined on
the reference lattice: each particle is tied to a lattice site and
interacts with a fixed set of neighbors. In contrast, first-principles
crystallization problems must treat the particles as
indistinguishable, so no underlying lattice can be presupposed through
the choice of which particle interacts with which.  Instead, the
lattice must emerge spontaneously from minimizing an energy that is
invariant under particle permutations. Below we propose a calibration
that addresses this issue by working directly with the Voronoi
tessellation of the configuration, its geometry and, through Euler's
formula, its topology, which are all insensitive to such permutations.

In order to capture the long-range linear deformation, we need some
quantitative notion of how well $\triangle$ fits into $\T_N^\lambda$.
Note that any covolume-one lattice $\Lambda \subset \R^2$ satisfies
$\Lambda = L \triangle$ for some $L \in \operatorname{SL}_2(\R)$.

\begin{definition}
  For $L \in \operatorname{SL}_2(\R)$, we define the logarithmic
  strain $\eps(L) \geq 0$ to be such that the singular values of $L$
  are $e^{\pm\eps(L)}$.  We say that $L$ is compatible with
  $\T^\lambda_N$ if $L \triangle$ is $\T^\lambda_N$-periodic, and in
  this case we call $D^\lambda_N(L) := L^{-1} \T^\lambda_N$ the
  periodic reference domain associated with $L$.
\end{definition}

\noindent We note that in the above definition $L$ is a rotation if
and only if $\eps(L) = 0$.

\medskip

For $\{a_i\} \in \mathcal{A}_N^\lambda$, we consider the total excess
\begin{align}
  E(\{a_i\}):=N(w(\{a_i\})-\wt),
\end{align}
and state our rigidity theorem in terms of the value of the total
excess for a given configuration.

\begin{theorem}\label{thm:rigidity}
  There exist explicit, universal constants $d_0>0$, $c > 0$ and
  $C>0$, and $\alpha_0 \in (0, {\pi \over 30})$ and
  $\delta_0 \in (0, \frac{1}{10} d_\triangle)$, with the following
  properties: Let $\lambda \in (0,1]$, let $N \in \N$ be sufficiently
  large, and let $\{a_i\} \in \mathcal{A}_N^\lambda$ be such that all
  particles are at least distance $2d_0$ apart.
  \begin{enumerate}[(i)]
  \item For all but up to $c^{-1} E(\{a_i\})$ particles, the Voronoi
    cells are \emph{well-behaved} in the sense that they are all
    hexagons, the distance from the generator to the supporting line
    of each edge lies in
    $[d_\triangle - \delta_0, d_\triangle + \delta_0]$, with the
    closest point on the edge, and the angle between the outward
    normals of the adjacent edges lies in
    $[{\pi \over 3} - \alpha_0, {\pi \over 3} + \alpha_0]$.
  \item If all Voronoi cells are well-behaved, there exists a
    compatible $ L \in \operatorname{SL}_2(\R)$ and
    $u : \R^2 \to \R^2$ piecewise affine and $D^\lambda_N(L)$-periodic
    such that we have
    \begin{align}
%       L\Lambda & = T_N^a,\\
      \{a_i\} & = \T^\lambda_N \cap \left( L + u \right)(\triangle),
    \end{align}
    and the Korn-type inequality
    \begin{align}\label{eq:korn}
      \int_{D^\lambda_N(L)} |\nabla u|^2 \intd x + 4 N \sinh^2
      \eps(L) 
      &  \leq C E(\{a_i\}). 
    \end{align}
  \end{enumerate}
\end{theorem}

In particular, we get the Korn-type inequality \eqref{eq:korn}
whenever the excess is smaller than $c$.  This, of course, leaves the
question of whether minimizers only have well-behaved Voronoi cells
for all $\lambda \in (0, 1]$ and all sufficiently large $N$, when the
system is expected to forget about the finite size effects.
Surprisingly, we find that this is not always the case. For
simplicity, we present a result to that effect for square tori.

\begin{theorem}
  \label{thm:goodbad}
  Let $\lambda = 1$ and $N \in \N$. Then there exist
  $N_\mathrm{good} \geq N$ and $N_\mathrm{bad} \geq N$ with the
  following properties:
  \begin{enumerate}[(i)]
  \item Any minimizer of $w$ over
    $\mathcal{A}^\lambda_{N_\mathrm{good}}$ only has well-behaved
    cells, and thus the inequality \eqref{eq:korn} holds. Furthermore,
    every minimizer is of the form
    $\{a_i\} = (a_1 + L \triangle) \cap \T^\lambda_{N_\mathrm{good}}$
    for some compatible $L \in \operatorname{SL}_2(\R)$. In
    particular, minimizers are Bravais lattices.
  \item Any minimizer of $w$ over
    $\mathcal{A}^\lambda_{N_\mathrm{bad}}$ has ill-behaved cells. In
    particular, no minimizer is a Bravais lattice.
  \end{enumerate}
\end{theorem}
\noindent The fact that the presence of ill-behaved cells in Theorem
\ref{thm:goodbad}(ii) forces non-Bravais minimizers follows from an
elementary defect-count argument that gives $E \geq c N$ for some
$c > 0$ independent of $N$ for a Bravais lattice with ill-behaved
cells, contradicting the sublinear behavior of the excess for
minimizers as $N \to \infty$.

We note that an analogous dependence of optimal energies on the
particle number $N$ has been observed on the sphere. The problem of
distributing $N$ charges on the sphere so as to minimize their Coulomb
repulsion goes back to Thomson \cite{thomson04} and is a classical
problem in its own right
\cite{saff97,smale98,borodachov19,brauchart15}. It is closely related
to Wigner crystallization in the plane: locally, optimal
configurations are expected to resemble the triangular lattice, and
the conjectured next-order term in the asymptotics of the minimal
energy is given by the energy of the triangular lattice
\cite{brauchart12}, which in the logarithmic case is linked to the
planar renormalized energy \cite{betermin18r}.

On the sphere, defects are necessarily forced by topology: by Euler's
formula, the Voronoi cells carry a total disclination charge of at
least $12$ (see, e.g., \cite{bowick00,bausch03,bowick09}). On a flat
torus, by contrast, topology forces no defects, yet for certain
particle numbers we find that defects are forced by the arithmetic
mismatch between the torus and the triangular lattice. Numerical
studies of the minimal Riesz energy per pair on the sphere also reveal
concavity defects at selected ``magic'' particle numbers
\cite{nerattini14}. This raises the question of whether arithmetic
effects analogous to those found here on tori also contribute to
frustration on the sphere, beyond the defects required by topology.

\section{Outline of the strategy}\label{sec:outline}

In this announcement, we focus on the basic strategy to prove the
minimality of the triangular lattice, Theorem
\ref{thm:bound}, and the rigidity estimates behind Theorem
  \ref{thm:rigidity}, by exhibiting the calibration argument without
complete proofs.  The remaining conclusions we draw are more standard
and we will leave them for the forthcoming paper.

\subsection{Null-Lagrangians of charged, convex
  polygons} \label{sec:decomposition_cell}

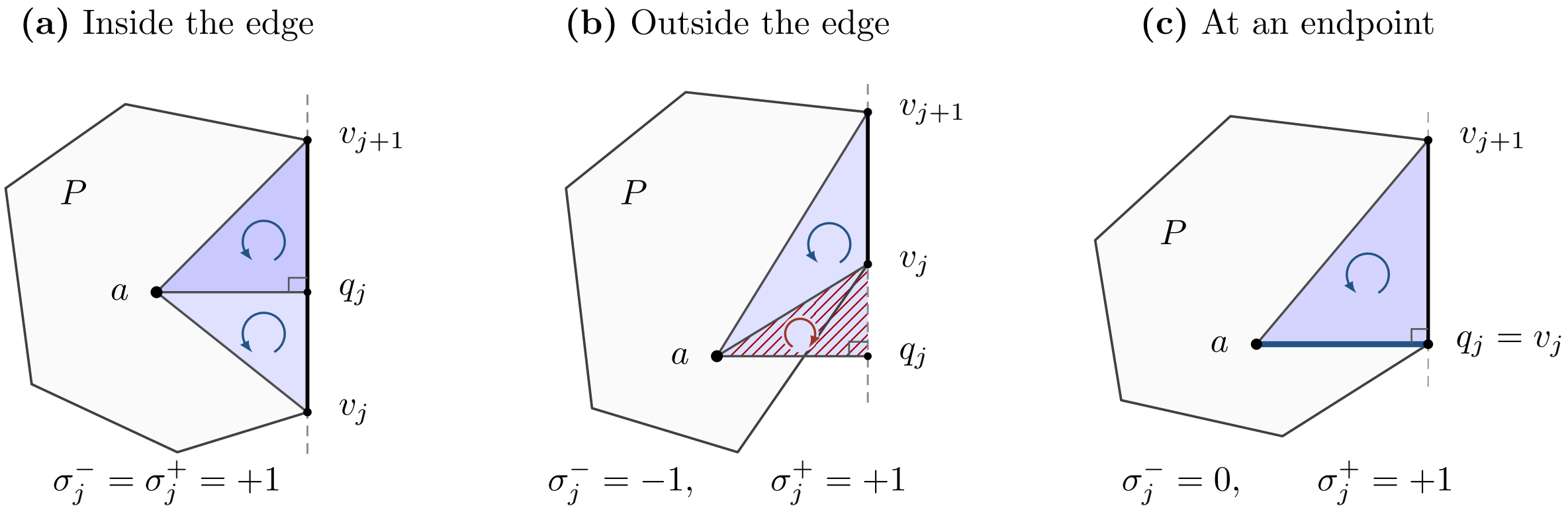
\begin{figure}[t]
  \centering
  % Requires tikz and the patterns, arrows.meta, bending libraries. q_j is the perpendicular foot.
\begin{tikzpicture}[x=1.04cm,y=.80cm,
  every node/.style={font=\small},
  polygon/.style={draw=black!75,line width=.7pt,line join=round},
  ray/.style={draw=black!70,line width=.65pt},
  support/.style={draw=black!45,densely dashed,line width=.55pt},
  positive/.style={fill=blue!12},
  negative/.style={pattern=north east lines,pattern color=red!60!black}]
\definecolor{signblue}{RGB}{35,83,135}
\definecolor{signred}{RGB}{157,55,42}

% (a) Both right triangles contribute positively.
\begin{scope}
  \coordinate (a) at (1.85,1.90);
  \coordinate (b) at (3.30,0.40);
  \coordinate (c) at (3.30,3.80);
  \coordinate (q) at (3.30,1.90);
  \path[fill=black!2] (b)--(c)--(1.55,4.25)--(0.40,3.20)
       --(0.65,0.75)--(2.05,-0.10)--cycle;
  \path[positive] (a)--(q)--(b)--cycle;
  \path[fill=blue!21] (a)--(q)--(c)--cycle;
  \draw[support] (3.30,-0.12)--(3.30,0.40);
  \draw[support] (3.30,3.80)--(3.30,4.40);
  \draw[polygon] (b)--(c)--(1.55,4.25)--(0.40,3.20)
       --(0.65,0.75)--(2.05,-0.10)--cycle;
  \draw[ray] (b)--(a)--(c);
  \draw[ray] (a)--(q);
  \draw[line width=1.1pt] (b)--(c);
  \draw[black!65,line width=.5pt] (3.12,1.90)--(3.12,2.08)--(3.30,2.08);
  \fill (a) circle (1.7pt) node[left=4pt] {$a$};
  \fill (b) circle (1.2pt) node[right=5pt] {$v_j$};
  \fill (c) circle (1.2pt) node[right=5pt] {$v_{j+1}$};
  \fill (q) circle (1.1pt) node[right=5pt] {$q_j$};
\begin{scope}[shift={(2.88,1.38)},x=1cm,y=1cm]
  \draw[signblue,line width=.65pt,-{Latex[bend,length=1.3mm,width=1.0mm]}]
    (-60:2.1mm) arc[start angle=-60,end angle=240,radius=2.1mm];
\end{scope}
\begin{scope}[shift={(2.88,2.53)},x=1cm,y=1cm]
  \draw[signblue,line width=.65pt,-{Latex[bend,length=1.3mm,width=1.0mm]}]
    (-60:2.1mm) arc[start angle=-60,end angle=240,radius=2.1mm];
\end{scope}
  \node at (1.05,3.15) {$P$};
  \node[anchor=south] at (1.95,4.85) {\textbf{(a)} Inside the edge};
  \node at (1.95,-.48) {$\sigma_j^- = \sigma_j^+ = +1$};
\end{scope}

% (b) The positive large triangle contains the negative small triangle.
\begin{scope}[xshift=5.60cm]
  \coordinate (a) at (1.85,1.10);
  \coordinate (b) at (3.30,2.25);
  \coordinate (c) at (3.30,4.15);
  \coordinate (q) at (3.30,1.10);
  \path[fill=black!2] (b)--(c)--(1.55,4.40)--(0.40,3.20)
       --(0.65,0.45)--(2.05,-0.10)--cycle;
  \path[positive] (a)--(q)--(c)--cycle;
  \path[positive] (a)--(q)--(b)--cycle;
  \path[negative] (a)--(q)--(b)--cycle;
  \draw[support] (3.30,0.52)--(b);
  \draw[support] (c)--(3.30,4.55);
  \draw[polygon] (b)--(c)--(1.55,4.40)--(0.40,3.20)
       --(0.65,0.45)--(2.05,-0.10)--cycle;
  \draw[ray] (a)--(c);
  \draw[ray] (a)--(b);
  \draw[ray] (a)--(q);
  \draw[line width=1.1pt] (b)--(c);
  \draw[black!65,line width=.5pt] (3.12,1.10)--(3.12,1.28)--(3.30,1.28);
  \fill (a) circle (1.7pt) node[left=4pt] {$a$};
  \fill (b) circle (1.2pt) node[right=5pt] {$v_j$};
  \fill (c) circle (1.2pt) node[right=5pt] {$v_{j+1}$};
  \fill (q) circle (1.1pt) node[right=5pt] {$q_j$};
\begin{scope}[shift={(2.65,1.38)},x=1cm,y=1cm]
  \fill[blue!12] (0,0) circle[radius=1.85mm];
  \draw[signred,line width=.65pt,-{Latex[bend,length=1.3mm,width=1.0mm]}]
    (240:1.5mm) arc[start angle=240,end angle=-60,radius=1.5mm];
\end{scope}
\begin{scope}[shift={(2.93,2.5)},x=1cm,y=1cm]
  \draw[signblue,line width=.65pt,-{Latex[bend,length=1.3mm,width=1.0mm]}]
    (-60:2.1mm) arc[start angle=-60,end angle=240,radius=2.1mm];
\end{scope}
  \node at (1.05,3.15) {$P$};
  \node[anchor=south] at (1.95,4.85) {\textbf{(b)} Outside the edge};
  \node at (1.95,-.48) {$\sigma_j^- = -1,\qquad \sigma_j^+ = +1$};
\end{scope}

% (c) The projection is an endpoint: one triangle collapses.
\begin{scope}[xshift=11.20cm]
\coordinate (a) at (1.65,1.25);
\coordinate (b) at (3.30,1.25);
\coordinate (c) at (3.30,3.80);
\path[fill=black!2] (b)--(c)--(1.40,4.10)--(.10,2.55)--(.35,.55)--(1.90,.10)--cycle;
\path[fill=blue!17] (a)--(b)--(c)--cycle;
\draw[black!75,line width=.7pt,line join=round]
  (b)--(c)--(1.40,4.10)--(.10,2.55)--(.35,.55)--(1.90,.10)--cycle;
\draw[black!40,densely dashed] (3.30,.72)--(b);
\draw[black!40,densely dashed] (c)--(3.30,4.18);
\draw[line width=1pt] (b)--(c);
\draw[black!70,line width=.65pt] (a)--(c);
\draw[signblue,line width=1.7pt] (a)--(b);
\draw[black!65,line width=.5pt] (3.14,1.25)--(3.14,1.44)--(3.30,1.44);
\fill (a) circle (1.6pt) node[left=4pt] {$a$};
\fill (b) circle (1.4pt) node[right=4pt] {$q_j=v_j$};
\fill (c) circle (1.2pt) node[right=5pt] {$v_{j+1}$};
\node at (.85,2.65) {$P$};
\begin{scope}[shift={(2.72,2.12)},x=1cm,y=1cm]
  \draw[signblue,line width=.65pt,-{Latex[bend,length=1.3mm,width=1.0mm]}]
    (-60:2.1mm) arc[start angle=-60,end angle=240,radius=2.1mm];
\end{scope}
\node[anchor=south] at (1.95,4.85) {\textbf{(c)} At an endpoint};
\node at (1.95,-.48) {$\sigma_j^-=0,\qquad \sigma_j^+=+1$};
\end{scope}

\end{tikzpicture}
  \caption{Signed decomposition associated with an edge of a convex
    polygon $P$ with charge $a$ in the interior. The point $q_j$ is
    the orthogonal projection of $a$ onto the supporting line of
    $[v_j,v_{j+1}]$.  (a) If $q_j$ lies in the relative interior of
    the edge, both right triangles are positively oriented.  (b) If
    $q_j$ lies beyond $v_j$, the larger right triangle
    $\operatorname{conv}\{a,q_j,v_{j+1}\}$ is positively oriented and
    the smaller triangle $\operatorname{conv}\{a,q_j,v_j\}$ (hatched)
    is oriented negatively. ``Subtracting'' the latter leaves the
    sector $\operatorname{conv}\{a,v_j,v_{j+1}\}$.  (c) If $q_j=v_j$,
    the triangle $T_j^-$ collapses to the segment $[a,q_j]$, with
    $\phi_{T_j^-} = h_{T_j^-}=0$ and $\sigma_j^-=0$; the other
    triangle has positive orientation.}
  \label{fig:decomposition}
\end{figure}

In order to define our notion of a null-Lagrangian, we break up a
convex polygon in the plane containing a charge in its
  interior into finitely many right triangles as follows: Project the
charge onto the supporting line of an edge.  Then each of the vertices
of the edge gives a right triangle.  If the projection lies in the
  relative interior of the edge, we orient the triangles
positively. If the projection lies outside the edge, one triangle
  receives a negative sign. If it coincides with an endpoint, the
  collapsed triangle receives sign zero and the other receives a
  positive sign. This process is illustrated in Figure
  \ref{fig:decomposition}. A calibration then records the oriented
area of a triangle, the oriented opening angle at the charge, and its
mere existence. The area and the opening angle fully determine a
non-degenerate right triangle up to rotations and reflections.

This construction is a signed version of the orthoscheme
  decomposition used by Rogers \cite{rogers58}, who introduced it in
general dimension.  In the language of Coxeter \cite{coxeter}, we
construct an orthoscheme flag decomposition.  Our approach also has an
interpretation in terms of discrete exterior calculus \cite{hirani03},
which is a framework for structure-preserving discretizations of
  differential operators.  Note that Hales' proof of the Kepler
conjecture also uses the Rogers decomposition framework in order to
track volume, solid angle and dihedral angles \cite{hales05}.  Roughly
speaking, he then uses a linear programming approach along with a
lengthy case distinction to close his argument with angle sums and the
Euler characteristic of the sphere.  In that sense, Hales provides a
piecewise calibration.  In contrast, our calibration is a single
null-Lagrangian, which we will choose to be tangent to the energy at
the triangular lattice.  This eventually gives us uniqueness and
rigidity, while in the Kepler setting already uniqueness fails.

\subsubsection{The case of oriented, right triangles with charge at a
  vertex}\label{sec:triangle}

We start by parametrizing the triangles.  Given a charge $a \in \R^2$,
we say that $(T, \sigma)$ with $T\subset \R^2$ and
$\sigma \in \{\pm 1,0\}$ is an oriented right triangle with
charge at $a$ if there exists an orthogonal map $R_T \in O(2)$
and lengths $d_T>0$ and $h_T \geq 0$ such that
  \begin{align}
    T = \operatorname{conv}
    \left\{ a,\ a+d_TR_Te_1,\ a+d_TR_Te_1+h_TR_Te_2 \right\}.
  \end{align}
  If $\sigma = 0$, then $h_T = 0$ and the triangle degenerates to a
  line segment of length $d_T$. If $\sigma \neq 0$, then $h_T > 0$ and
  the set $T$ is the right triangle with apex at $a$, adjacent leg
  $d_T$ and opposite leg $h_T$. In both cases, the opening angle at
  $a$ is $\phi_T = \arctan (h_T / d_T) \in [0,\frac{\pi}{2})$, and
  $d_T$ is the distance from $a$ to the foot of the perpendicular. We
  prescribe the sign $\sigma$ independently of $\det R_T$ -- in the
  non-degenerate case, the latter distinguishes the two mirror
  placements of the triangle, not its orientation.

Let $\mathcal{T}_a$ be the set of all such triangles.  Given
$\xi = (\alpha, \beta, \gamma) \in \R^3$, the null-Lagrangian of
signed, charged right triangles is now the map
$w_\xi : \mathcal{T}_a \to \R$ defined by
\begin{align}\label{def:NL_triangle}
  w_\xi(T, \sigma) := \sigma  \left( \alpha |T| + \beta
  \phi_T \right) + \frac{\gamma}{2},
\end{align}
where $|T|$ is the area of the triangle $T$.

\subsubsection{A decomposition of charged, convex polygons into right
  triangles}

For the sake of completeness and to fix notation, we present the
details of the signed decomposition without relying on the
literature \cite{rogers58}.

We consider a closed convex polygon $P \subset \R^2$ with a
charge positioned at $a \in \operatorname{int}P$.  Let its
vertices be given as $v_j \in \R^2$ with $j=1,\ldots, J_P$, with
$J_P \geq 3$ and $v_{J_P+1} := v_1$. We order the vertices
  counterclockwise and parametrize the edges by the line
segments $l_j (s) := s v_{j+1} + (1-s) v_j$ for $s\in [0,1]$ and
$j=1,\ldots,J_P$.

Let $1 \leq j \leq J_P$ and $s_j \in \R$ be such that the nearest
point projection of $a$ onto the line $l_j(s)$ for $s \in \R$ is given
by $q_j = l_j(s_j)$.  We then get triangles
\begin{align}
  T_j^+ &  := \operatorname{conv}\{ a, q_j, v_{j+1}  \},\\
  T_j^- &  := \operatorname{conv}\{ a,v_j,  q_j \}.
\end{align}
As $T_j^\pm$ need not be a subset of $P$, we also sign the triangles with
\begin{align}
	\sigma_j^+  := \begin{cases}
		1 & \text{ if } s_j < 1,\\
		0 & \text{ if } s_j = 1,\\
		-1 & \text{ if } s_j >1,
	\end{cases} \qquad
	\sigma_j^-  := \begin{cases}
		1 & \text{ if } s_j >0 ,\\
		0 & \text{ if } s_j = 0,\\
		-1 & \text{ if } s_j < 0.
	\end{cases}
\end{align}
It is straightforward to check that
$(T_j^\pm , \sigma_j^\pm) \in \mathcal{T}_a$.  We denote the set
of decomposition triangles as
\begin{align}
  \mathcal{T}_P := \left\{ ( T_j^\pm, \sigma_j^\pm) : j=1,\ldots,
  J_P \right\}.
\end{align}
Here the index $j$ labels the edge $[v_j,v_{j+1}]$.

Extending $w_\xi$ for $\xi \in \R^3$ to charged, convex polygons, we
see that $w_\xi$ consists of an area term, an angle term, and an edge
counting term.

\begin{lemma}\label{lemma:calibration_cell}
  Let $\mathcal{P}_a$ be the set of convex polygons $P \subset \R^2$
  with a charge at $a \in \operatorname{int} P$.  Then, for all
  $\xi \in \R^3$ the map $w_\xi : \mathcal{P}_a \to \R$ defined by
	\begin{align}\label{def:NL_polygon}
          w_\xi (P) := \sum_{(T, \sigma) \in \mathcal{T}_P}
          w_\xi(T, \sigma)
	\end{align}
	satisfies
	\begin{align}
		w_\xi (P)  = \alpha |P| + 2\pi \beta + \gamma J_P.
	\end{align}
\end{lemma}

For the Voronoi cell $P_\triangle$ associated with the origin in the
triangular lattice $\triangle$, these definitions simplify
significantly. Indeed, we have $J_{P_\triangle}=6$, and the twelve
decomposition triangles are positively oriented and mutually
congruent. They are obtained by rotating $T_1^+$ and $T_1^-$ through
multiples of $\pi/3$. The corresponding sides and angles for each such
triangle $T_\triangle$ are
\begin{align}
  \phi_{\triangle} & = \frac{\pi}{6},\\
  d_{\triangle} & = \frac{1}{\sqrt[4]{12}}, \label{eq:dtriangle}\\
  h_\triangle& := \frac{d_\triangle}{\sqrt{3}},\\
  |T_\triangle| & = \frac{1}{12},\\
  w_\xi(T_\triangle, 1) & = \frac{\alpha}{12} +\frac{\pi \beta
                               }{6} + \frac{\gamma}{2}. 
\end{align}

\subsubsection{Null-Lagrangians of periodic Voronoi diagrams}

\begin{definition}
  For $\{a_i\} \in \mathcal{A}_N^\lambda$, we define the Voronoi cell
  $P_i \subset \R^2$ of the charge $a_i$ by considering the periodic
  lifting
  $\cup_{i=1}^N \left( a_i + \sqrt{N \lambda} \, \Z e_1 + \sqrt{N /
      \lambda} \, \Z e_2 \right)$ and using the Euclidean distance in
  $\R^2$.  For $\xi \in \R^3$, the Voronoi null-Lagrangian
  $w_\xi : \mathcal{A}_N^\lambda \to \R$ is simply the map
\begin{align}
  w_\xi(\{a_i\}) := \frac{1}{N} \sum_{i=1}^N  w_\xi(P_i).
\end{align}
\end{definition}
The analogue of Lemma \ref{lemma:calibration_cell} now exploits the
global topology of $\T_N^\lambda$.

\begin{lemma}\label{lemma:calibration_diagram}
  Let $\{a_i\} \in \mathcal{A}_N^\lambda$, let $\xi \in \R^3$, and
  consider the corresponding null-Lagrangian $w_\xi$. Then
  \begin{align}
    \label{eq:weuler}
    w_\xi(\{a_i\}) = \alpha + 2\pi\beta + 6\gamma
    - \frac{2\gamma}{N} \sum_{v \in \mathcal{V}} (\deg(v) - 3),
  \end{align}
  where $\mathcal V$ is the set of Voronoi vertices in
    $\T_N^\lambda$ and $\deg(v)$ is the number of Voronoi edges
    meeting at a lift of $v$ in the periodic Voronoi tessellation of
    $\R^2$.
\end{lemma}

As a result of the additional vertex sum on the right-hand side of
\eqref{eq:weuler}, calling $w_\xi$ a null-Lagrangian of Voronoi
diagrams is a bit of a misnomer.  However, since $\deg(v)\ge3$, for
$\gamma<0$ and $\alpha+2\pi\beta+6\gamma=w_\xi(P_\triangle)$, we have
$w_\xi(\{a_i\})\ge w_\xi(P_\triangle)$, and $w_\xi$ can be understood
as a calibration of the triangular lattice in this problem.

All the remaining work lies in reducing the problem of Wigner
crystallization to calibrating the triangular lattice.

\subsection{Building the calibration}

In the previous section, we built null-Lagrangians from the ground up,
starting with triangles.  To build the calibration, we now work in the
reverse order: Starting with the Coulomb interaction in its
Fenchel--Legendre duality representation, we use an explicit
comparison potential to localize a lower bound on the energy to the
triangular column decomposition associated with the Voronoi cells.
The lower bound then turns into an integral that only depends on two
parameters, namely the lengths of the two legs of a right triangle at
the base of each column.  Finally, we fit a null-Lagrangian to the
triangular lattice to first order, and prove that this provides a
lower bound that is coercive to second order, where the computer-aided
part of the proof lies.

\subsubsection{Localizing the Coulomb interaction}\label{sec:localize}

The basic tool is Fenchel--Legendre duality, which in this problem
turns out to give a concave representation of the Coulomb interaction
$w$ in terms of test potentials \cite{lms:jns20,dmrs:sima20}.

\begin{lemma}\label{lem:dual}
  Let $\{a_i\} \in \mathcal{A}_N^\lambda$ and $X_i=(a_i,0)$ for
  $i=1,\ldots, N$.  Let $U$ be as in Definition \ref{def:U}.  Let
  $V \in C^{0,1}_{\mathrm{loc}}( \T_N^\lambda \times \R \setminus
  \{X_i\})$ be such that $V-U \in H^1(\T_N^\lambda \times \R)$, and
  suppose that for all $i =1,\ldots, N$ the map
  $V_i(X) := V(X) - \frac{1}{|X-X_i|}$ has a Lipschitz-continuous
  extension to $X=X_i$ in a neighborhood of $X_i$.  Consider
\begin{align}
  I(V):= - \lim_{\eps \to 0}\left(\frac{1}{8\pi} \int_{(\T_N^\lambda
  \times \R) \setminus \cup_{i=1}^N B_\eps(X_i)} |\nabla  V |^2 \intd X -
  \frac{N}{2\eps}   \right)  
  + \sum_{i=1}^N V_i(X_i) - \int_{\T_N^\lambda}  V(\cdot,0) \intd x ,
\end{align}
where the limit exists.
Then we have
\begin{align}
  w(\{a_i\}) = \frac{I(U)}{N} =  \frac{I(V)}{N} +\frac{1}{8\pi
  N}\int_{\T_N^\lambda \times\R}|\nabla U-\nabla V|^2\intd X \geq
  \frac{I(V)}{N} . 
\end{align}
\end{lemma}

This means that we can get lower bounds for the energy $w$ by
constructing a suitable comparison potential $V$, Voronoi cell by
Voronoi cell, or even triangle by triangle.

\begin{definition}
  Let $(T, \sigma)\in \mathcal{T}_0$ be an oriented triangle
  as in Section \ref{sec:triangle} with charge at the origin, lengths
  $d_T>0$, $h_T\geq 0$, and opening angle
  $\phi_T = \arctan(h_T / d_T) \in [0,\frac{\pi}{2}) $.  We use
  cylindrical coordinates $r>0$, $\phi \in [0,\phi_T] $, and
  $z \in \R$, and assume $R_T=\operatorname{id}_{\R^2}$ for
  definiteness.  Let $s(\phi) := d_T \tan \phi \in [0, h_T]$
  and let
    $t(\phi) := d_T \sec \phi \in \left[ d_T, \sqrt{d_T^2 + h_T^2} \,
    \right]$ be the distance from the charge to the edge in direction
  $\phi$, see Figure \ref{fig:match_lengths}.  Then we take the
    comparison potential $V_T : T \times \R \to \R$ defined as
\begin{align}
  V_T(r \cos \phi, r \sin \phi, z) := V(t(\phi); r,z)
\end{align}
for $r \in (0,t(\phi)]$ and $z \in \R$, where we define
$V(t;\cdot, \cdot)$ for $t>0$ as follows:

We distinguish three cases in terms of the in- and outradii
$r_\triangle^{\mathrm{in}} := d_\triangle$ and
$r_\triangle^{\mathrm{out}} := \frac{2d_\triangle}{\sqrt{3}}$ of
$P_\triangle$.

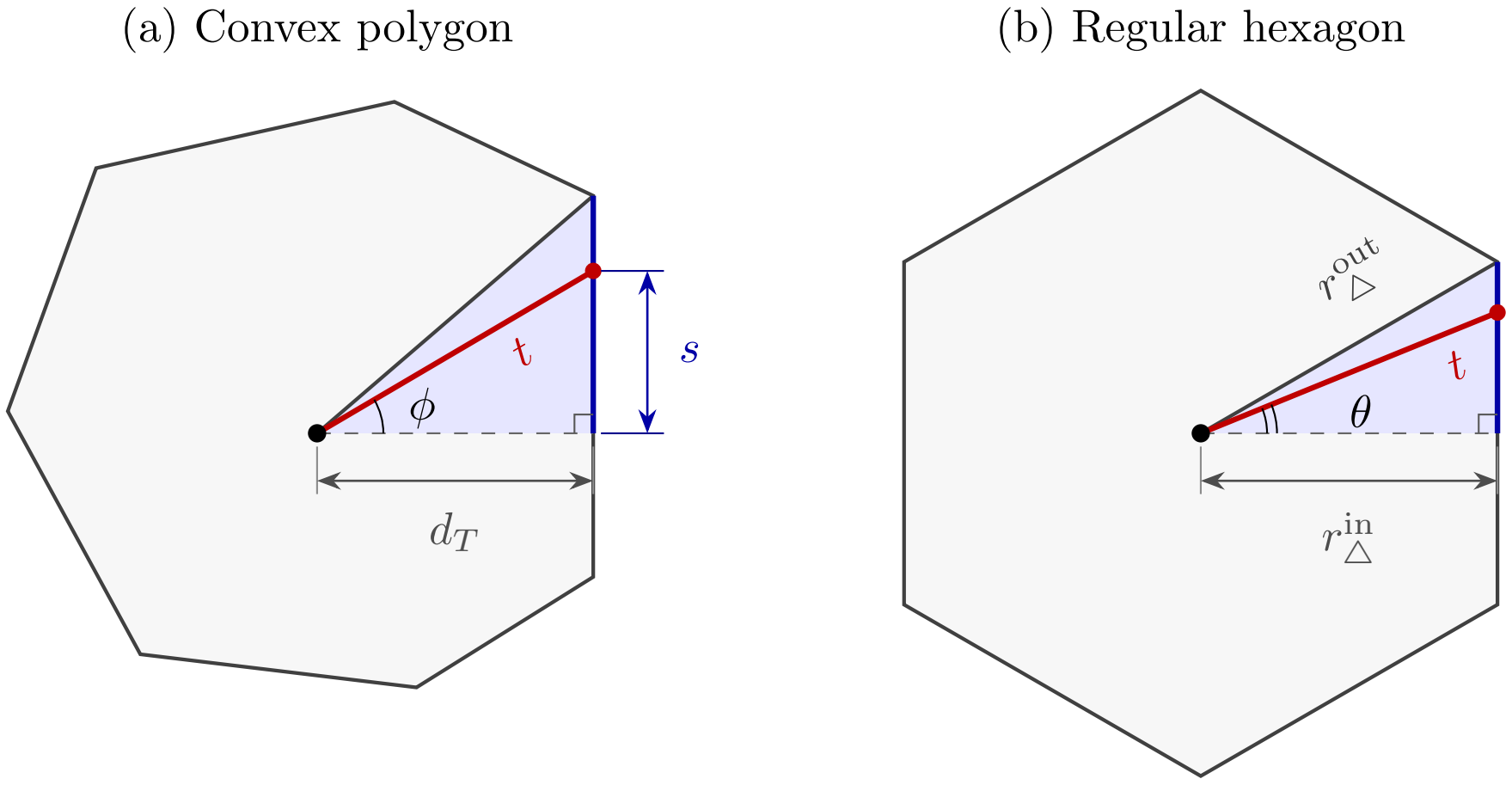
\begin{figure}[t]
  \centering
  % Requires TikZ and arrows.meta.
\begin{tikzpicture}[x=.85cm,y=.85cm,>=Stealth,font=\small,
 outline/.style={line width=.8pt,black!75},
 ray/.style={line width=1.2pt,red!75!black}]
\def\matchgeneralx{2.5}
\def\matchgeneraly{2.15}
\def\matchrefx{2.686}
\def\matchradius{2.9}
\pgfmathsetmacro{\matchgeneralrayy}{sqrt(\matchradius*\matchradius-\matchgeneralx*\matchgeneralx)}
\pgfmathsetmacro{\matchrefheight}{\matchrefx/sqrt(3)}
\pgfmathsetmacro{\matchrefradius}{2*\matchrefheight}
\pgfmathsetmacro{\matchrefrayy}{sqrt(\matchradius*\matchradius-\matchrefx*\matchrefx)}
\pgfmathsetmacro{\matchgeneralangle}{acos(\matchgeneralx/\matchradius)}
\pgfmathsetmacro{\matchrefangle}{acos(\matchrefx/\matchradius)}
\begin{scope}
 \fill[black!3] (2.5,-1.3)--(2.5,2.15)--(.7,3.0)--(-2,2.4)
  --(-2.8,.2)--(-1.6,-2)--(.9,-2.3)--cycle;
 \fill[blue!10] (0,0)--(\matchgeneralx,0)--(\matchgeneralx,\matchgeneraly)--cycle;
 \draw[outline] (2.5,-1.3)--(2.5,2.15)--(.7,3.0)--(-2,2.4)
  --(-2.8,.2)--(-1.6,-2)--(.9,-2.3)--cycle;
 \draw[outline] (0,0)--(\matchgeneralx,\matchgeneraly);
 \draw[dashed,black!60] (0,0)--(\matchgeneralx,0);
 \draw[blue!65!black,line width=1.2pt] (\matchgeneralx,0)--(\matchgeneralx,\matchgeneraly);
 \draw[ray] (0,0)--(\matchgeneralx,\matchgeneralrayy) node[pos=.68,below,sloped] {$t$};
 \draw[black!65] (\matchgeneralx-.17,0)--(\matchgeneralx-.17,.17)--(\matchgeneralx,.17);
 \draw (.6,0) arc[start angle=0,end angle=\matchgeneralangle,radius=.6];
 \fill (0,0) circle (2pt);
 \fill[red!75!black] (\matchgeneralx,\matchgeneralrayy) circle (1.8pt);
 \draw[black!45,line width=.4pt] (0,-.12)--(0,-.55);
 \draw[black!45,line width=.4pt] (\matchgeneralx,-.12)--(\matchgeneralx,-.55);
 \draw[<->,black!70,line width=.5pt] (0,-.43)--(\matchgeneralx,-.43)
   node[midway,below=3pt] {$d_T$};
 \draw[blue!55!black,line width=.4pt] (\matchgeneralx+.07,0)--(\matchgeneralx+.64,0);
 \draw[blue!55!black,line width=.4pt] (\matchgeneralx+.07,\matchgeneralrayy)--(\matchgeneralx+.64,\matchgeneralrayy);
 \draw[<->,blue!65!black,line width=.5pt]
   (\matchgeneralx+.49,0)--(\matchgeneralx+.49,\matchgeneralrayy)
   node[midway,right=3pt] {$s$};
 \node at (.95,.23) {$\phi$};
 \node at (0,3.65) {(a) Convex polygon};
\end{scope}
\begin{scope}[shift={(8,0)}]
 \fill[black!3] (\matchrefx,\matchrefheight)--(0,\matchrefradius)
  --(-\matchrefx,\matchrefheight)--(-\matchrefx,-\matchrefheight)
  --(0,-\matchrefradius)--(\matchrefx,-\matchrefheight)--cycle;
 \fill[blue!10] (0,0)--(\matchrefx,0)--(\matchrefx,\matchrefheight)--cycle;
 \draw[outline] (\matchrefx,\matchrefheight)--(0,\matchrefradius)
  --(-\matchrefx,\matchrefheight)--(-\matchrefx,-\matchrefheight)
  --(0,-\matchrefradius)--(\matchrefx,-\matchrefheight)--cycle;
 \draw[outline] (0,0)--(\matchrefx,\matchrefheight) node[pos=.62,above=3pt,sloped] {$r_\triangle^{\mathrm{out}}$};
 \draw[dashed,black!60] (0,0)--(\matchrefx,0);
 \draw[blue!65!black,line width=1.2pt] (\matchrefx,0)--(\matchrefx,\matchrefheight);
 \draw[ray] (0,0)--(\matchrefx,\matchrefrayy) node[pos=.82,below,sloped] {$t$};
 \draw[black!65] (\matchrefx-.17,0)--(\matchrefx-.17,.17)--(\matchrefx,.17);
 \draw (.6,0) arc[start angle=0,end angle=\matchrefangle,radius=.6];
 \draw (.69,0) arc[start angle=0,end angle=\matchrefangle,radius=.69];
 \fill (0,0) circle (2pt);
 \fill[red!75!black] (\matchrefx,\matchrefrayy) circle (1.8pt);
 \draw[black!45,line width=.4pt] (0,-.12)--(0,-.55);
 \draw[black!45,line width=.4pt] (\matchrefx,-.12)--(\matchrefx,-.55);
 \draw[<->,black!70,line width=.5pt] (0,-.43)--(\matchrefx,-.43)
   node[midway,below=3pt] {$r_\triangle^{\mathrm{in}}$};
 \node at (1.45,.20) {$\theta$};
 
 \node at (0,3.65) {(b) Regular hexagon};
\end{scope}
\end{tikzpicture}
  \caption{(a) Sketch of a Voronoi cell $P$ showing the right
      triangle $T$ with an edge at distance $d_T$ from the charge. The
      distance from the charge to the edge along the ray with polar
      angle $\phi$ is $t$ and the height at the intersection of the
      edge with that ray is $s$. (b) Sketch of the Voronoi cell
      $P_\triangle$, showing the corresponding right triangle and the
      unique polar angle $\theta\in [0,\frac{\pi}{6}]$ for which the
      distance from the charge to the edge is equal to $t$ when
      $t \in [r_\triangle^{\mathrm{in}},
      r_\triangle^{\mathrm{out}}]$.   \label{fig:match_lengths} }
\end{figure}

\begin{itemize}
\item If
  $t \in[r_\triangle^{\mathrm{in}},r_\triangle^{\mathrm{out}}]$, we
  can match $t$ to the length of a line in direction
  $\theta(t) \in [0,\frac{\pi}{6}]$ from the center to the boundary
  of the Voronoi cell $P_\triangle$ belonging to the triangular
  lattice $\triangle$.  In other words, we define $V_T$ along the line
  in direction $\phi$ via
  \begin{align}
    V(t; r, z) := U_\triangle (r, \theta(t), z)
  \end{align}
  for $\theta(t) := \arccos(r_\triangle^{\mathrm{in}}/t)$,
  $r \in (0,t]$, and $z\in \R$.  This choice is forced if we want
  $V_T= U_\triangle$ for $T = T_\triangle$.
  
\item If $t >r_\triangle^{\mathrm{out}}$, we take the triangular
  potential in the direction of a vertex
  \begin{align}
    V(t ;r, z) := U_\triangle
    \left(\min\left\{r,r_\triangle^{\mathrm{out}}\right\},
    \frac{\pi}{6}, z\right) 
  \end{align}
  for $r \in (0,t]$, and $z\in \R$.  Essentially, this means extending
  $\theta(t) := \frac{\pi}{6}$ as a constant above the range
  $[r_\triangle^{\mathrm{in}},r_\triangle^{\mathrm{out}}]$.
  This constant radial extension matches the vertex-ray potential
and its radial derivative at $r=r_\triangle^{\mathrm{out}}$, since
lattice symmetry implies
$\partial_r U_\triangle(r_\triangle^{\mathrm{out}},\pi/6,z)=0$
for every $z\in\R$.

\item If $t<r_\triangle^{\mathrm{in}}$, we define
  \begin{align}
    V(t;r,z)
    := U_\triangle(r,0,z)
    - \left(1-\frac{t}{r_\triangle^{\mathrm{in}}}\right)
      \left(\frac{t}{r_\triangle^{\mathrm{in}}}\right)^{12}
      \left.\partial_\phi^2
      U_\triangle(r,\phi,z)\right|_{\phi=0}
  \end{align}
  for $r\in(0,t]$ and $z\in\R$.
  This is a damped first-order continuation of the exact profile
  across $t=r_\triangle^{\mathrm{in}}$: it matches both the value
  and the first derivative with respect to $t$ at the join.
  The factor $(t/r_\triangle^{\mathrm{in}})^{12}$ suppresses the
  correction for short radial lengths.
\end{itemize}
\end{definition}

We record the following basic properties of $V_T$.

\begin{lemma}\label{lem:field}
  We have
  $V_{T_\triangle} =U_\triangle|_{T_\triangle \times \R}$.
  Furthermore, for all $r >0$ and $z\in \R$, the map
  $t \mapsto V(t;r,z)$ for $t \geq r$ is $C^1$, including at the
  joins.  If $T \in \mathcal{T}_0$ is a right triangle with apex at
  $0$, then the following holds:
 \begin{enumerate}[(i)]
 \item The map $X\mapsto V_T(X)-\frac1{|X|}$ has a
   Lipschitz-continuous extension to the origin with value
    \begin{equation}\label{eq:point-value}
      U_\triangle^{\mathrm{reg}}(0)=2w_\triangle.
    \end{equation}
    \item The boundary values of
    $V_T$ for $x \in T$ on the base only depend on $|x|$ and $z$.
  \item The maps $V_T$ and $\nabla V_T$ decay exponentially as
    $|z|\to\infty$, uniformly in $x\in T$.
  \end{enumerate}
\end{lemma}

We emphasize that these comparison potentials are compatible across
Voronoi edges.  Indeed, let $P_i$ and $P_j$ be adjacent cells of the
lifted Voronoi tessellation, with charges at $a_i$ and $a_j$, and
denote their comparison potentials by $V_i$ and $V_j$. For every point
$x$ on their common edge, we have $t:=|x-a_i|=|x-a_j|$, and hence, for
every $z\in\R$,
\begin{align*}
  V_i(x,z)=V(t;t,z)=V_j(x,z).
\end{align*}
Within each cell, the potentials also agree along the rays
through its vertices, since the adjacent sectors have the same
radial endpoint there. Thus the local constructions glue to a
continuous periodic potential away from the charges.
Together with the regularity and decay properties in
Lemma~\ref{lem:field}, this gives an admissible comparison
potential for Lemma~\ref{lem:dual}.

\subsubsection{The lower bound at the triangle level}

In view of Lemma \ref{lem:field}, we can define the lower bound
functional associated with a positively oriented triangle
$T \in \mathcal{T}_0$ as
\begin{align}\label{def:comparison_energy_single_cell}
  \begin{split}
    I\left(T\right) & := - \lim_{\eps \to 0}\left(\frac{1}{8\pi}
      \int_{T \times \R \setminus B_\eps(0)} |\nabla V_T |^2
      \intd X - \frac{ \mathcal{H}^2\left(\partial B_\eps(0 )
          \cap (T \times \R)
        \right)  }{8\pi \eps^3}\right) \\
    & \qquad + \frac{\phi_T}{\pi} w_\triangle - \int_{T} V_T(\cdot,0)
    \, \intd x .
%	& = - \lim_{\eps \to 0}\left(\frac{1}{N} \int_{V \times \R \setminus B_\eps(\{0\})} |\nabla  U'_V|^2 \intd X - \frac{1}{2\eps}   \right) 
%	 + \frac{1}{N}\fint_{V}  U'_V(\cdot,0) \intd x - \frac{\Zh}{N}
  \end{split}
\end{align}
For a general oriented triangle $(T, \sigma) \in \mathcal{T}_0$,
  we then simply set
  \begin{align}
    I(T, \sigma) := \sigma I(T'),
  \end{align}
 where $T'$ is the positively oriented version of $T$. This
  includes the case of a degenerate triangle, for which
  $I(T, \sigma) := 0$, consistently with the limit as $h_T\to 0$.

  In the following, we first consider positively oriented triangles.
  Observe that
\begin{align}
	w_\triangle = 12 I(T_\triangle),
\end{align}
i.e., the lower bound is sharp at the triangular lattice.  Using the
definition of the comparison potential, we can dramatically reduce the
complexity of integration to two functions of a single variable on
vertical slices of triangular columns. Since $V$ is even in $z$, we
can restrict the integration to $z>0$.  For $t>0$, set
\begin{align}
  D_\eps(t):=\{(r,z):0<r<t,\ z>0,\ r^2+z^2>\eps^2\}
\end{align}
and define
\begin{align}
  f(t)&:=-\int_0^t V(t;r,0)\,r\,\intd r \nonumber\\
  &\quad-\frac{1}{4\pi}\lim_{\eps\to0}
  \left(
    \int_{D_\eps(t)}
    \bigl(|\partial_r V(t;r,z)|^2
         +|\partial_z V(t;r,z)|^2\bigr)
    r\,\intd r\,\intd z-\frac1\eps
  \right),\\
  e(t)&:=\frac{t^2}{4\pi}\int_0^t\int_0^\infty
    |\partial_t V(t;r,z)|^2\,\intd z\,\frac{\intd r}{r}
    \geq0.
\end{align}
The function $f(t)$ collects the radial and vertical gradient terms
and the background contribution per unit polar angle, with the Coulomb
singularity subtracted. The function $e(t)$ accounts for the angular
gradient term, since 
\begin{align}
  \partial_\phi V_T(r,\phi,z)
  =t(\phi)\tan\phi\,\partial_t V(t(\phi);r,z).
\end{align}
Its contribution to $I(T)$ is therefore $-e(t(\phi))\tan^2\phi$ per
unit polar angle.

\begin{lemma}\label{lemma:sector_reduction}
  The functions $e,f:(0,\infty)\to\R$ defined above are continuous
  and piecewise smooth. For every positively oriented triangle
  $T$, we have
  \begin{align}\label{eq:sector_reduction}
    I(T)
    =\int_0^{\phi_T}
      \left(f(t(\phi))-e(t(\phi))\tan^2\phi\right)\intd\phi
      +\frac{\phi_T}{\pi}w_\triangle.
  \end{align}
  The identity also holds for degenerate triangles, with both
  sides equal to zero.
\end{lemma}

In order to remove the trigonometric function $t(\phi)$ in the
integration \eqref{eq:sector_reduction}, we can also parametrize
$T = T(d,h)$ in terms of its leg lengths $d$ and $h$, and integrate
over $s = d \tan \phi$ instead.  In this formulation, we have
$t = \sqrt{d^2 + s^2}$, and we get
\begin{align}
  I(T(d,h))= \int_0^{h} \frac{ d^2 f\left(\sqrt{d^2 + s^2}\right) -
  s^2e\left(\sqrt{d^2 + s^2}\right)}{d(d^2 +s^2)} \intd s +
  \frac{w_\triangle }{\pi} \arctan \frac{h}{d}. 
\end{align}

\subsubsection{Evaluation of $f(t)$ and $e(t)$}
\label{sec:evaluation-et-ft}

The functions $f(t)$ and $e(t)$ are computed from the Ewald
representation of $U_\triangle$, which splits the potential into
rapidly convergent sums over the triangular lattice and its reciprocal
lattice
\begin{align}
  \triangle^*
  &=v_1^*\Z+v_2^*\Z,
  &v_1^*&=(\sqrt{3}\,d_\triangle,-d_\triangle),
  &v_2^*&=(0,2d_\triangle).
\end{align}
These generators satisfy $v_i^*\cdot v_j=\delta_{ij}$.
Writing $X=(x,z)$ and $\rho=|X|$, the representation with Ewald
parameter $\sqrt{\pi}$ is, for $z\geq0$,
\begin{align}
  U_\triangle(X)
  &=\frac1{\rho}+U_\triangle^{\mathrm{reg}}(X),\\
  U_\triangle^{\mathrm{reg}}(x,z)
  &=-\frac{\operatorname{erf}(\sqrt{\pi}\rho)}{\rho}
    +\sum_{p\in\triangle\setminus\{0\}}
      \frac{\operatorname{erfc}(\sqrt{\pi}|X-(p,0)|)}
           {|X-(p,0)|}
    \nonumber\\
  &\quad+\sum_{k\in\triangle^*\setminus\{0\}}
      \cos(2\pi k\cdot x)\,K_{|k|}(z)
    -2\left(e^{-\pi z^2}
      -\pi z\operatorname{erfc}(\sqrt{\pi}z)\right),\\
  K_\kappa(z)
  &:=\frac{1}{2\kappa}
    \left(
      e^{2\pi\kappa z}
        \operatorname{erfc}\bigl(\sqrt{\pi}(\kappa+z)\bigr)
      +e^{-2\pi\kappa z}
        \operatorname{erfc}\bigl(\sqrt{\pi}(\kappa-z)\bigr)
    \right),
    \qquad \kappa>0.
\end{align}
Here
\begin{align}
  \operatorname{erf}(u)
  :=\frac{2}{\sqrt{\pi}}\int_0^u e^{-s^2}\,\intd s,
  \qquad
  \operatorname{erfc}(u):=1-\operatorname{erf}(u),
\end{align}
and the regular self term is interpreted by continuity at $\rho=0$.
The potential is extended evenly to $z<0$. Both lattice sums have
Gaussian decay in the lattice indices on bounded spatial regions.
The derivatives needed to evaluate $V$ and its energy are obtained
by differentiating these sums term by term.

To evaluate $f(t)$, we integrate the singular contribution analytically,
cancelling the explicit counterterm in its definition. The integral
defining $e(t)$ requires no such subtraction, since the Coulomb
singularity is independent of $t$. The remaining integrals are
evaluated by quadrature with explicit remainder bounds. For large
$|z|$, we use the exponentially convergent Fourier representation
\begin{align}
  U_\triangle(x,z)
  =\sum_{k\in\triangle^*\setminus\{0\}}
    \frac{\cos(2\pi k\cdot x)}{|k|}
    e^{-2\pi|k||z|},
  \qquad z\neq0,
\end{align}
which also provides bounds on the vertical tails.

Interval arithmetic, together with bounds on the omitted lattice terms
and quadrature errors, yield enclosures of $e(t)$, $f(t)$, and their
required derivatives over intervals of $t$, using the methodology of
\cite{mn:cmp26+}. At the joins, both one-sided formulas are
included. For $t\geq r_\triangle^{\mathrm{out}}$, the frozen
continuation gives $e(t)=0$ and makes $f(t)$ affine in $t^2$, so
numerical evaluation is needed only on a bounded range of $t$. 

\subsubsection{The calibration coefficients and the calibration bound}

We now fit the calibration coefficients $\xi \in \R^3$ from Section
\ref{sec:decomposition_cell} to first order to
$I(T(d_\triangle, h_\triangle))$.  It turns out that this already
fully determines the calibration -- at least under the above choice of
the comparison potential $V_T$.

\begin{lemma}
  There exists a unique vector
  $\xi^* = (\alpha^*,\beta^*,\gamma^*) \in \R^3$ such that
  \begin{align}
    I(T(d_\triangle,h_\triangle)) & =
                                    w_{\xi^*}(T(d_\triangle,h_\triangle)),\\ 
    \partial_d I(T(d_\triangle,h_\triangle)) &= \partial_d
                                               w_{\xi^*}(T(d_\triangle,h_\triangle)),\\ 
    \partial_h I(T(d_\triangle,h_\triangle)) &= \partial_h
                                               w_{\xi^*}(T(d_\triangle,h_\triangle)), 
  \end{align}
  which is computable in terms of the functions $f(t)$ and $e(t)$ from
  Lemma \ref{lemma:sector_reduction}. Furthermore, we have
    $\alpha^* > 0$, $\beta^* < 0$ and $\gamma^* < 0$.
\end{lemma}

\noindent In particular, we have
  \begin{align}
    \label{eq:cal*}
    \alpha^* + 2 \pi \beta^* + 6 \gamma^* = w_\triangle.
  \end{align}
  Numerically, we get $\alpha^* \approx 0.980258$,
  $\beta^* \approx -0.466966$, and
  $\gamma^* \approx -0.0011228$. Notice the relative
  smallness of the value of $\gamma^*$.

Therefore, everything now reduces to proving
$I(T(d,h)) \geq w_{\xi^*}(T(d,h))$ for the lengths $d>0$ and
$h\geq 0$ we can expect in a minimizing configuration
$a \in \mathcal{A}_N^\lambda$.  At least if $\T_N^\lambda$ is
sufficiently big, adapting a Lieb-type separation argument
\cite{lewin19} ensures that all charges are at least a
certain explicit universal distance apart.

As usual, we use the Euclidean distance in
  $\R^2 / (\sqrt{N \lambda} \, \Z \times \sqrt{N/\lambda} \, \Z)$.

\begin{proposition}	
  Let $d_0 := 1/\sqrt{8 \pi}$. For all $N \in \N$ sufficiently
  large, any two charges $a_i$ and $a_j$ with $i\neq j$ of a minimizer
  $\{a_i\} \in \mathcal{A}_N^\lambda$ of $w$ satisfy
	\begin{align}
		|a_i-a_j| \geq 2d_0.
	\end{align}
\end{proposition}

 For fixed $\lambda$ and sufficiently large $N$, we also have
  $\sqrt{N\lambda}\geq 2d_0$, so that each charge is separated from
  its own periodic copies by at least $2d_0$.  Consequently, every
  decomposition triangle of a minimizing configuration satisfies
  $d_T\geq d_0$.   There are three cases: The
first case corresponds to the situation where the two triangles
associated with a Voronoi edge are positively oriented, the second
case handles one of them being negatively oriented, and the third
  case tackles degenerate triangles. This is summarized in the
  following proposition.

\begin{proposition}\label{prop:computer}
  Let $d\geq d_0$.
  \begin{enumerate}[(i)]
  \item For all $h > 0$, we have
    \begin{equation}\label{eq:computer-i}
      I(T(d,h))\geq w_{\xi^*}(T(d,h)),
    \end{equation}
    with equality if and only if $d=d_\triangle$ and $h=h_\triangle$.
  \item For all $0 < h_0<h_1$, we have
    \begin{equation}\label{eq:computer-ii}
      I(T(d,h_1))-I(T(d,h_0))
      > w_{\xi^*}(T(d,h_1))-w_{\xi^*}(T(d,h_0))+\gamma^*,
    \end{equation}
    where $T(d,h)$ denotes the positively oriented triangle.
    \item For $h=0$, we have
        \begin{align}
          I(T(d,0)) > w_{\xi^*}(T(d,0)).
        \end{align}
  \end{enumerate}
\end{proposition}

  \begin{remark}
    The proof of Proposition \ref{prop:computer} in fact shows that
    the calibration deficit $I(T(d,h))-w_{\xi^*}(T(d,h))$ bounds a
    positive multiple of $(d-d_\triangle)^2+(h-h_\triangle)^2$ near
    $(d_\triangle,h_\triangle)$ and is uniformly positive outside any
    fixed neighborhood of this point in the admissible region
    $d\geq d_0$, $h\geq0$.
  \end{remark}

\begin{figure}[t]
  \centering
  \includegraphics[width=10cm]{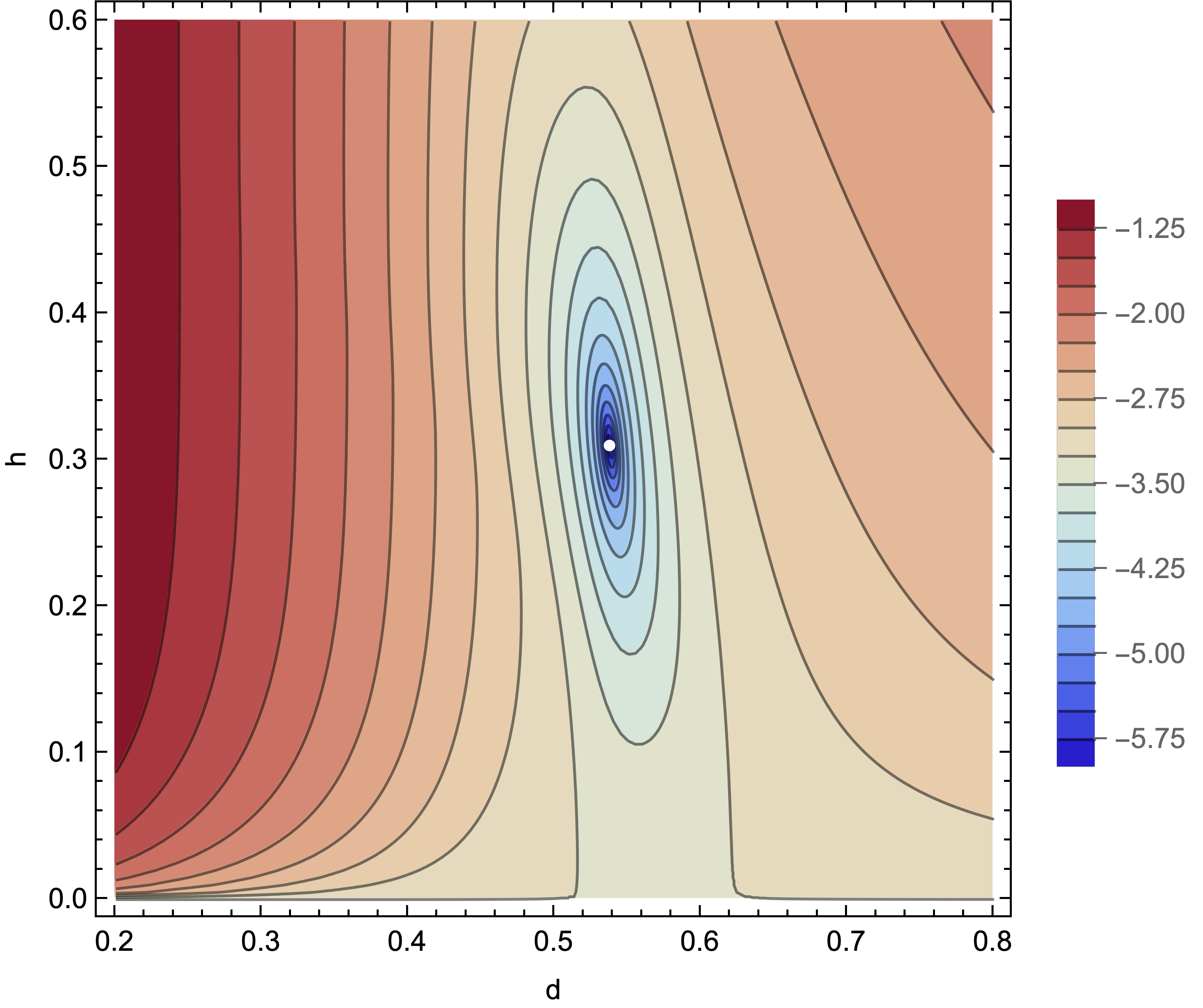}
  \caption{Plot of $\log_{10}( I(T(d,h)) - w_{\xi^*}(T(d,h)))$ as a
    function of $d$ and $h$. The white dot indicates the point
    $(d_\triangle, h_\triangle)$.}
  \label{fig:psi}
\end{figure}

  The result of Proposition \ref{prop:computer}(i) can be summarized
  by plotting the difference $I(T(d,h))-w_{\xi^*}(T(d,h))$ in the
  relevant range of $(d, h)$, see Figure \ref{fig:psi}. Proposition
  \ref{prop:computer}(ii) treats a Voronoi edge whose perpendicular
  projection of the charge lies outside the edge. Its decomposition
  consists of a larger positively oriented triangle $T_1=T(d,h_1)$ and
  a smaller negatively oriented triangle $T_0=T(d,h_0)$, with
  $0<h_0<h_1$. Since the constant term $\frac12 \gamma^* < 0$ in the
  null-Lagrangian is independent of the orientation, we have
  \begin{align}
    w_{\xi^*}(T_1,1)+w_{\xi^*}(T_0,-1)
    =w_{\xi^*}(T_1,1)-w_{\xi^*}(T_0,1)+\gamma^*.
  \end{align}
  Thus part~(ii) states that the combined energy $I(T_1)-I(T_0)$
  strictly exceeds the null-Lagrangian of the signed pair. This does
  not follow by subtracting the two inequalities in Proposition
  \ref{prop:computer}(i).

Let $\{a_i\} \in \mathcal A^\lambda_N$ be a minimizing
  configuration on a sufficiently large torus. Combining the preceding
  estimates gives
  \begin{multline}
    \label{eq:assembly}
    Nw(\{a_i\}) \ge I(V) =\sum_i\sum_{(T,\sigma)\in\mathcal T_{P_i}}
    I(T, \sigma) \ \ge\ \sum_i
    w_{\xi^*}(P_i)  \\
    =N\Big(\alpha^*+2\pi\beta^*+
    6\gamma^*-\frac{2\gamma^*}N\sum_v(\deg v-3)\Big)\ \ge\
    Nw_\triangle. \qquad
  \end{multline}
  Equality excludes negatively oriented and degenerate triangles and
  forces every remaining triangle to be congruent to
  $T_\triangle$. Hence every Voronoi cell is a regular unit-area
  hexagon, and the lifted configuration is a covolume-one triangular
  lattice. Finally, periodic repetition leaves the energy per particle
  unchanged and removes the restriction to sufficiently large
  tori. This proves Theorem \ref{thm:bound}.
  
  The remaining results combine quantitative coercivity of the
  calibration with lattice stability estimates and arithmetic
  constructions. Their proofs will be given in the forthcoming paper.

\bibliographystyle{plain}

\bibliography{../../nonlin,../../stat,../../mura}

\end{document}